\documentclass{article}
\usepackage{times}
\usepackage{amsfonts,latexsym}
\usepackage{amsmath}
\usepackage{amssymb}
\usepackage{amsthm}
\usepackage{xcolor}
\usepackage{microtype}
\usepackage[colorlinks=true, citecolor=blue, linkcolor=blue, urlcolor=black]{hyperref}
\usepackage[pagewise]{lineno}

\newcommand{\R}{\mathbb R}

\newtheorem{theorem}{Theorem}[section]
\newtheorem{lemma}{Lemma}

\newtheorem{definition}{Definition}[section]
\newtheorem{remark}{Remark}[section]

\newlength{\defbaselineskip}
\newcommand{\setlinespacing}[2]%
{\setlength{\baselineskip}{#1 \defbaselineskip}}

\makeatletter

\@addtoreset{equation}{section}
\makeatother

\newcommand{\subjclass}[1]{\par\medskip\noindent\textbf{2010 Mathematics Subject Classification.} #1\par}
\newcommand{\keywords}[1]{\par\medskip\noindent\textbf{Key words and phrases.} #1\par}

\begin{document}

\title{Weak solutions for a class of singular weighted \(\frac{N}{2}\)-biharmonic elliptic problems with exponential growth in the whole Euclidean space}

\author{Brahim Dridi\thanks{Department of Mathematics, Preparatory Institute for Engineering Studies El Manar, University of Tunis El Manar, Tunisia. E-mail: brahim.dridi@ipeiem.utm.tn; ORCID: 0000-0001-5863-029X. }\textsuperscript{*}}

\date{}

\maketitle

\thispagestyle{empty}

\begin{abstract}
We investigate the existence of weak solutions to the weighted \(\frac{N}{2}\)-biharmonic equation
\[
\Delta \Big(w_{\sigma}(x)\,a(|\Delta \varphi|^{\frac{N}{2}})\,|\Delta \varphi|^{\frac{N}{2}-2}\Delta \varphi\Big)
-\operatorname{div}\!\left(|\nabla \varphi|^{\frac{N}{2}-2}\nabla \varphi\right)
+|\varphi|^{\frac{N}{2}-2}\varphi = f(\varphi)
\quad \text{in } \mathbb{R}^N,
\]
where \(N\ge 4\) and \(w_{\sigma}(x)\) is a singular logarithmic weight. The nonlinearity \(f(\varphi)\) is a superlinear continuous function exhibiting either exponential subcritical or exponential critical growth in the sense of Adams' inequalities on the whole Euclidean space, while \(a\) is a \(C^1\) function. Our main tool is the Nehari manifold method, combined with the quantitative deformation lemma. The results cover a broad class of problems.
\end{abstract}



%%%%%%%%%%%%%%%%%%%%%%%%%%%%%%%%%%%%%%%%%%%%%%%%%%%%%%%%%%%%%%%%%%%%%%%%%%%%%%%%%%%%%%%%%%%%
\section{Introduction and Main Results}

In this paper, we investigate the existence of weak solutions for the following class of quasilinear problems:
\begin{equation}\label{eq:1.1}
\mathcal{B}_{N/2,a}(\varphi) :=
\Delta \Big(w_{\sigma}(x)a(|\Delta \varphi|^\frac{N}{2})|\Delta \varphi|^{\frac{N}{2}-2}\Delta \varphi\Big)
- \operatorname{div}\!\left(|\nabla \varphi|^{\frac{N}{2}-2}\nabla \varphi\right)
+ |\varphi|^{\frac{N}{2}-2}\varphi = f(\varphi) \quad \text{in } \mathbb{R}^N,
\end{equation}
where \(N\ge4\), and the singular logarithmic weight is given by
\begin{equation}\label{eq:1.2}
w_{\sigma}(x)=
\begin{cases}
\left(\log \left(\frac{e}{|x|}\right)\right)^{\sigma(\frac{N}{2}-1)} & \text{if } |x|<1, \\[2mm]
\chi(|x|) & \text{if } |x|\geq 1,
\end{cases}
\end{equation}
with \(\displaystyle\frac{N^2-4N+2}{N(N-2)}<\sigma<1\) and \(\chi:[1,+\infty[\rightarrow[1,+\infty[\) a continuous function such that \(\chi(1)=1\) and \(\displaystyle\inf_{t\in[1,+\infty[}\chi(t)\ge1\).

The nonlinearity \(f:\mathbb{R}\to\mathbb{R}\) is continuous and exhibits exponential growth of the form \(e^{\alpha |s|^{\frac{N}{(N-2)(1-\sigma)}}}\) as \(|s|\rightarrow+\infty\) for some \(\alpha>0\).

The function \(a\) satisfies the following hypotheses:
\begin{enumerate}
   \item[\((a_1)\)] The function \(a\) belongs to \(C^1\), and there exist constants \(k_1, k_2 > 0\) such that
\[
k_1  \leq a(t) \leq k_2 , \quad \text{for all } t > 0.
\]

   \item[\((a_2)\)] The map \(t \mapsto A(t^\frac{N}{2})\) is convex on \((0,\infty)\), where \(\displaystyle A(t) = \int_{0}^{t} a(s) \, ds\).

   \item[\((a_3)\)] The function \(a\) is decreasing on \((0,+\infty)\), that is,
\[
a'(t)<0,\qquad \text{for all }t>0.
\]
\end{enumerate}

\begin{remark}
The condition \((a_3)\) implies that \(A(t)\geq a(t)t\) for all \(t\geq 0\). Also, the function \(\displaystyle t \mapsto \frac{a(t)}{t}\) is decreasing for \(t > 0\).
\end{remark}

For the function \(\chi\), we assume that
\begin{align}\label{1.1}
\int^{+\infty}_{1} \frac{1}{t(\chi(t))^{\frac{1}{N-1}}} dt<+\infty.
\end{align}
In addition, we make the following assumptions: there is a constant \(M>0\) such that
\begin{equation}\label{1.2}
    \frac{1}{r^{\frac{N^2}{2}}}\left(\int_{1}^{r} t^{N-1} \chi(t) dt\right)\left(\int_{1}^{r} \frac{t^{N-1}}{\chi(t)} dt\right)^{\frac{N}{2}-1} \leq M, \quad \forall r \geq 1,
\end{equation}
\begin{equation}\label{1.3}
    \frac{1}{r^{\frac{N^2}{2}}}\left(\int_{1}^{r} t^{N-1} \chi(t) dt\right) \leq M, \quad \forall r \geq 1,
\end{equation}
and
\begin{equation}\label{1.4}
    \frac{\max_{r \leq t \leq 4 r} \chi(t)}{\min_{r \leq t \leq 4 r} \chi(t)} \leq M, \quad \forall r \geq 1.
\end{equation}
Conditions \eqref{1.2}, \eqref{1.3} and \eqref{1.4} ensure that the weight \(w_{\sigma}\) belongs to the Muckenhoupt class \(A_{N/2}\) (see \cite{AOJ,BJ2025}). Here are some examples of functions \(\chi:[1,+\infty[\rightarrow[1,+\infty[\) satisfying \eqref{1.2}, \eqref{1.3} and \eqref{1.4}:

$\bullet$ Any continuous and positive function \(\chi\) such that \(\chi(1)=1\) and
\[
1\le\inf_{t\geq1}\chi(t)\leq\sup_{t\geq1}\chi(t)<+\infty.
\]

$\bullet$ \(\chi(t)=t^{\sigma}\), \(0<\sigma<\frac{N^2}{2}-N\).

$\bullet$ \(\chi(t)=1+\log^{\tau}t\), \(\tau>1\).

\subsection{Historical Background and Motivation}

We begin by recalling the development of the concept of exponential growth in Sobolev spaces. This notion of critical exponential growth was extended to higher-order Sobolev spaces through Adams' fundamental work \cite{Ada}. More precisely, Adams proved that for \(m \in \mathbb{N}\) and \(\Omega\) an open bounded subset of \(\mathbb{R}^N\) with \(m<N\), there exists a positive constant \(C_{m,N}\) such that
\begin{equation}\label{eq:1.31}
\displaystyle\sup_{{\varphi\in W_{0}^{m,\frac{N}{m}}(\Omega), |\nabla^m \varphi|_{\frac{N}{m}} \leq 1}}
\int_{\Omega}~e^{\displaystyle \beta_{0} |\varphi|^{\frac{N}{N-m}}}~dx \leq C_{m,N} \vert \Omega\vert,
\end{equation}
where \(W_{0}^{m,\frac{N}{m}}(\Omega)\) denotes the \(m^{th}\)-order Sobolev space, \(\nabla^m \varphi\) represents the \(m^{th}\)-order gradient of \(\varphi\), defined as
\[
\nabla^m \varphi := \left\{ \begin{array}{ll} 
\displaystyle\Delta^{\frac{m}{2}} \varphi, & \mbox{if } m \mbox{ is even}, \\[2mm]
\displaystyle\nabla\Delta^{\frac{m-1}{2}} \varphi , & \mbox{if } m \mbox{ is odd},
\end{array}\right.
\]
and
\[
\beta_{0} = \beta_{0}(m,N) :=  \frac{N}{\omega_{N-1}} \left\{ \begin{array}{ll}
\displaystyle\Big[ \frac{\pi^{\frac{N}{2}} 2^m \Gamma (\frac{m}{2}) }{\Gamma (\frac{N-m}{2}) }\Big]^{\frac{N}{N-m}}, & \mbox{if } m \mbox{ is even}, \\[2mm]
\displaystyle\Big[ \frac{\pi^{\frac{N}{2}} 2^m \Gamma (\frac{m+1}{2}) }{\Gamma (\frac{N-m+1}{2}) }\Big]^{\frac{N}{N-m}}, & \mbox{if } m \mbox{ is odd}.
\end{array}\right.
\]
In the particular case where \(N = 4\) and \(m = 2\), inequality \eqref{eq:1.31} takes the form
\begin{equation}\label{eq:1.311}
\displaystyle\sup_{{\varphi\in W_{0}^{2,2}(\Omega), |\Delta \varphi|_{2} \leq 1}}
\int_{\Omega}~e^{\displaystyle 32 \pi^2 |\varphi|^{2}}~dx \leq C \vert \Omega\vert.
\end{equation}
Ruf and Sani \cite{BRFS} derived an Adams-type inequality involving higher-order even derivatives on unbounded domains in \(\mathbb{R}^N\). For odd derivative order \(m\), Lam and Lu \cite{LL5} obtained a sharp form of the Adams inequality. In a subsequent work \cite{LL4}, the same authors developed a unified framework applicable to all derivative orders \(m\), including fractional ones, using rearrangement techniques.

More recently, Adams-type inequalities have been extended to Sobolev spaces with logarithmic weights. In particular, Wang and Zhu \cite{WZ} established an inequality in the unit ball \(B\subset\mathbb{R}^4\) with weight \(w=(\log\frac{e}{|x|})^\sigma\), \(\sigma\in(0,1)\):
\begin{equation}\label{eq:1.4}
 \displaystyle\sup_{{\varphi\in W_{0,rad}^{2,2}(B,\omega_{\sigma}), \|\varphi\| \leq 1}}
 \int_{\mathbb{R}^N}~e^{\displaystyle\alpha|\varphi|^{\frac{2}{1-\sigma} }}~dx < \infty~~~~\Leftrightarrow~~~~ \alpha\leq \alpha_{\sigma}=4[8\pi^{2}(1-\sigma)]^{\frac{1}{1-\sigma}}.
 \end{equation}
Zhao and Zhu \cite{HM} extended this result to the radial weighted Sobolev space \(W_{0,rad}^{2,\frac{N}{2}}(B,w)\) in dimension \(N\ge4\):
\begin{theorem}[\cite{HM}] \label{th1.2} 
Let \(\sigma\in(0,1)\) and let \(w\) be given by (\ref{eq:1.2}) restricted to the unit ball. Then
\begin{equation}\label{eq:1.3}
AD(\alpha_{\sigma}, \sigma)= \sup_{\substack{\varphi\in W_{0,rad}^{2,\frac{N}{2}}(B,w),\|\Delta \varphi\| \leq 1}}
 \int_{\mathbb{R}^N}~\exp{\Big(\displaystyle\alpha|\varphi|^{\frac{N}{(N-2)(1-\sigma)} }}\Big)dx < +\infty
 \end{equation}
holds if and only if
\[
\alpha\leq \alpha_{\sigma}=N\Big[(N-2)^{\frac{N}{2}}NV_N\Big]^{\frac{2}{(N-2)(1-\sigma)}}(1-\sigma)^{\frac{1}{(1-\sigma)}},
\]
 where \(\displaystyle V_N=\frac{\pi^{\frac{N}{2}}}{\Gamma(\frac{N}{2}+1)}\) is the volume of the unit ball \(B\) in \(\R^{N}\).
\end{theorem}

The decisive step for our work is the global version of \eqref{eq:1.3} in the whole space \(\mathbb{R}^N\), obtained by Baraket and Jaidane \cite{BJ2025}.

\begin{theorem}[\cite{BJ2025}, Theorem 5] \label{th1.3}
Let \(\gamma:=\frac{N}{(N-2)(1-\sigma)}\), \(\sigma\in\left(\frac{N^2-4N+2}{N(N-2)},1\right)\) and \(w_\sigma\) given by \eqref{eq:1.2}. Let
\[
E=\Big\{\varphi\in L^{\frac{N}{2}}_{rad}(\mathbb{R}^N)\;:\;
\int_{\mathbb{R}^N}\big(w_\sigma(x)|\Delta \varphi|^{\frac{N}{2}}+|\nabla \varphi|^{\frac{N}{2}}+|\varphi|^{\frac{N}{2}}\big)\,dx<+\infty\Big\},
\]
endowed with the norm
\[
\|\varphi\|^{\frac{N}{2}}=\int_{\mathbb{R}^N}w_\sigma(x)|\Delta \varphi|^{\frac{N}{2}}\,dx+\int_{\mathbb{R}^N}|\nabla \varphi|^{\frac{N}{2}}\,dx+\int_{\mathbb{R}^N}|\varphi|^{\frac{N}{2}}\,dx.
\]
Then:
\begin{itemize}
\item[(i)] \(\displaystyle\int_{\mathbb{R}^N}\big(e^{|\varphi|^{\gamma}}-1\big)\,dx<+\infty\) for all \(\varphi\in E\);
\item[(ii)] \(\displaystyle\sup_{\substack{\varphi\in E\\ \|\varphi\|\le1}}\int_{\mathbb{R}^N}\big(e^{\alpha|\varphi|^{\gamma}}-1\big)\,dx<+\infty\;\Longleftrightarrow\;\alpha\le\alpha_\sigma\), where
\[
\alpha_\sigma=N\big[(N-2)NV_N\big]^{\frac{2}{(N-2)(1-\sigma)}}(1-\sigma)^{\frac{1}{1-\sigma}}.
\]
\end{itemize}
\end{theorem}

Setting \(\gamma:=\displaystyle\frac{N}{(N-2)(1-\sigma)}\), inequality \eqref{eq:1.3} and Theorem \ref{th1.3} lead to the following definition: we say that \(f\) has critical exponential growth at \(+\infty\) if there exists some \(\alpha_{0}>0\) such that
\begin{equation*}\label{eq:1.5}
\lim_{|s|\rightarrow +\infty}\frac{|f(s)|}{e^{\alpha |s|^{\gamma}}-1}=0, \quad \forall \alpha \mbox{ with } \alpha_{0}<\alpha\leq \alpha_{\sigma},
\end{equation*}
and
\begin{equation}\label{eq:1.6}
\lim_{|s|\rightarrow +\infty}\frac{|f(s)|}{e^{\alpha |s|^{\gamma}}-1}=+\infty, \quad \forall \alpha<\alpha_{0}\leq \alpha_{\sigma}.
\end{equation}
We say that \(f\) has subcritical growth at infinity if
\begin{align}\label{sub}
\lim_{|s|\rightarrow +\infty}\frac{|f(s)|}{e^{\alpha s^{\gamma}}-1}=0,~~~\forall~\alpha>0.
\end{align}

\subsection{Assumptions on the Nonlinearity}

We now state our assumptions on \(f\). We consider problem \eqref{eq:1.1} under subcritical or critical exponential growth nonlinearities. Furthermore, we assume that \(f(t)\) satisfies the following conditions:
\begin{enumerate}
 \item[\((f_1)\)] \(f: \mathbb{R}\rightarrow\mathbb{R}\) is \(C^{1}\).

\item[\((f_2)\)] The following limit holds:
\[ \lim_{{|t| \to 0^{+}}} \dfrac{f(t)}{|t|^{\beta-1}} = 0, \] with $\beta>\frac{N}{2}.$

\item[\((f_3)\)] There exists  $\theta>\frac{Nk_2}{2\min(k_1,1)}$, such that
\[ 0 < \theta F(t) \leq f(t)t, \quad \text{for all } t\in \mathbb{R}\setminus\{0\}, \]
where \(F(t) = \int_0^t f(s)\,ds\).

\item[\((f_4)\)] The function \(f\) is odd on \(\mathbb{R}\), and the function
\[
t\longmapsto \frac{f(t)}{|t|^{\frac{N}{2}-2}\,t}
\]
is decreasing on \((-\infty,0)\) and increasing on \((0,+\infty)\).

\item[\((f_5)\)] There exist $r>\frac{N\max(k_2,1)}{2\min(k_1,1)}$, \(\tau > \max( \tau^*,1)\), and \(\delta > 0\) such that
\[ \operatorname{sign}(t)f(t) \geq \tau |t|^{r-1}, \mbox{ for all }t\in \mathbb{R}\setminus\{0\}, \]
where

\[
\tau_*=\left[\frac{N\theta c_r}{2\min(k_1,1)\theta-Nk_2}\left(\frac{\max(k_2,1)}{\min(k_1,1)}\right)^{\frac{2r}{2r-N}}\left(\frac{2(\alpha_0+\delta)}{\alpha_\sigma}\right)^{\frac{N}{2\gamma}}\right]^{\frac{2r-N}{N}}.
\]
\[ c_r = \inf_{\mathcal{N}_r} \mathcal{J}_r, \]
\begin{equation}
\displaystyle\mathcal{J}_r(\varphi) =   \frac{2}{N} \int_{\mathbb{R}^N}w_{\sigma}(x) A\left(|\Delta \varphi|^\frac{N}{2}\right) \, dx
+\frac{2}{N}\int_{\mathbb{R}^N}(|\nabla \varphi|^{\frac{N}{2}}+|\varphi|^{\frac{N}{2}})\,dx
- \frac{1}{r} \int_{\mathbb{R}^N} |\varphi|^r \,dx,
\end{equation}
and
\begin{equation}
\mathcal{N}_r =\big\{\varphi \in E\setminus\{0\} : \mathcal{J}'_r(\varphi)\varphi = 0\big\}.
\end{equation}
\end{enumerate}
The associated energy is given by
\[
\mathcal{J}(\varphi) = \frac{2}{N} \int_{\mathbb{R}^N}w_{\sigma}(x) A\left(|\Delta \varphi|^\frac{N}{2}\right) \, dx
+\frac{2}{N}\int_{\mathbb{R}^N}(|\nabla \varphi|^{\frac{N}{2}}+|\varphi|^{\frac{N}{2}})\,dx
- \int_{\mathbb{R}^N} F(\varphi) \, dx .
\]
It is well-defined on \(E\). Furthermore, \(\mathcal{J}\) is Fréchet differentiable, and its derivative is given by
\begin{align*}
\mathcal{J}'(\varphi)u
={}& \int_{\mathbb{R}^N} w_{\sigma}(x)\,a\!\left(|\Delta \varphi|^\frac{N}{2}\right)|\Delta \varphi|^{\frac{N}{2}-2}\Delta \varphi\,\Delta u \, dx \\
&+\int_{\mathbb{R}^N}|\nabla \varphi|^{\frac{N}{2}-2}\nabla \varphi\cdot\nabla u\,dx
+\int_{\mathbb{R}^N}|\varphi|^{\frac{N}{2}-2}\varphi u\,dx
- \int_{\mathbb{R}^N} f(\varphi)u \, dx,
\end{align*}
for all \(u \in E\).

\begin{definition}\label{def1.1}
We say that a function \(\varphi\in E\) is a weak solution to problem (\ref{eq:1.1}) if
\begin{equation}\nonumber
\mathcal{J}'(\varphi)u
= 0,
\quad \forall\,u \in E.
\end{equation}
\end{definition}
Clearly, \(\varphi\) is a weak solution to problem \((\ref{eq:1.1})\) if and only if \(\varphi\) is a critical point of the energy functional \(\mathcal{J}\), that is, \(\mathcal{J}'(\varphi)=0\) in the dual space \(E'\).

\subsection{Applications and Context}

In recent years, the study of existence of solutions for weighted elliptic problems, including weighted biharmonic problems, has been extensively investigated by many authors \cite{A, AJ,CR1,CR2,CR3,Aou,Z,BJ,DRI1,DRI2,DRI3,DRI4,RJ,RJ1,ZZ,CJ}. These types of problems arise in various physical and engineering contexts, including non-Newtonian fluids, reaction-diffusion problems, turbulent flows in porous media, image processing, the study of traveling waves in suspension bridges, radar imaging, mathematical biology, physics, and materials science. A notable example is the study of steady-state solutions in reaction-diffusion systems, which can describe physical phenomena such as the deformations of an elastic beam in equilibrium (see \cite{Goy,Tru}). Applications in micro-electromechanical systems, phase field models of multiphase systems, thin film theory, surface diffusion on solids, interface dynamics, and flow in Hele-Shaw cells are detailed in references \cite{Danet,Ferre,Myers}. Lazer and McKenna \cite{Frei} pointed out that this type of nonlinearity provides a model for studying traveling waves in suspension bridges \cite{AEG,PM,VR}.

\subsection{Main Results}

Our first result establishes the existence of a solution for \eqref{eq:1.1} in the exponential subcritical case.
\begin{theorem}\label{th:1.1}
Let \(f\) be a function with subcritical growth at \(+\infty\). Assume that conditions \((a_1)\)-\((a_3)\) and \((f_2)\)-\((f_4)\) hold. Then problem \eqref{eq:1.1} admits a nontrivial weak solution with minimal energy.
\end{theorem}

Our second result provides the existence of a weak solution for problem \eqref{eq:1.1} in the exponential critical case.
\begin{theorem}\label{th:1.2}
Let \(f\) be a function with critical growth at \(+\infty\) for some \(\alpha_0\). Assume that conditions \((a_1)\)-\((a_3)\) and \((f_1)\)-\((f_5)\) hold. Then problem \eqref{eq:1.1} admits a nontrivial weak solution with minimal energy.
\end{theorem}

\subsection{Principal Contributions}

The main contributions of this article are as follows:
\begin{itemize}
  \item The hypotheses on \(a\) are satisfied by a large class of operators, including the cases \(\Delta\big(w_{\sigma}(x)|\Delta \varphi|^{\frac{N}{2}-2}\Delta \varphi\big)\).
  \item The lack of homogeneity of the operator and the lack of regularity of the nonlinearity preclude the use of the Lagrange Multiplier Rule. Consequently, we employ a Deformation Lemma.
  \item The framework is the whole space \(\mathbb{R}^N\), \(N\ge4\), using the global Adams inequality of Baraket--Jaidane \cite{BJ2025}.
\end{itemize}

\begin{remark}\label{rem:positionnement}
The closest works to the present article are \cite{BDJM} and \cite{BJ2025}. In \cite{BDJM}, the authors studied a homogeneous weighted biharmonic problem in \(\mathbb{R}^4\) by means of the mountain pass theorem, using a global weight and an Adams inequality in \(\mathbb{R}^4\). In \cite{BJ2025}, the authors established the global Adams inequality in \(\mathbb{R}^N\) used here and studied the associated homogeneous problem. The main novelties here are: (i) the operator is \emph{non-homogeneous}, which prevents the use of the Lagrange multiplier rule and requires the quantitative deformation lemma together with degree theory (Lemma \ref{lem:2.5}); (ii) the nonlinearity is allowed to have \emph{critical exponential growth}, which requires the fine threshold \(\tau^*\) in \((f_5)\) and the compactness analysis of Section 4; (iii) the problem is set in \(\mathbb{R}^N\), \(N\ge4\), and combines the weighted \(\frac{N}{2}\)-biharmonic operator with an \(N/2\)-Laplacian and a lower-order term.
\end{remark}

\subsection{Organization of the Paper}

The paper is organized as follows: In Section 2, we introduce the variational framework and some technical lemmas. In Section 3, we prove Theorem \ref{th:1.1}. In Section 4, we establish some estimates and prove Theorem \ref{th:1.2}.

%%%%%%%%%%%%%%%%%%%%%%%%%%%%%%%%%%%%%%%%%%%%%%%%%%%%%%%%%%%%%%%%%%%%%%%%%%%%%%%%%%%%%%
\section{The variational framework and key technical lemmas}

In this work, we consider the second-order weighted radial Sobolev space given by
\[
E=\mbox{closure}\bigg\{\varphi\in C_{0,rad}^{\infty}(\mathbb{R}^N)~~|~~
\int_{\mathbb{R}^N}\big(w_\sigma(x)|\Delta \varphi|^{\frac{N}{2}}+|\nabla \varphi|^{\frac{N}{2}}+|\varphi|^{\frac{N}{2}}\big)dx<\infty\bigg\},
\]
endowed with the norm
\[\|\varphi\|^{\frac{N}{2}}= \int_{\mathbb{R}^N}w_{\sigma}(x)|\Delta \varphi|^{\frac{N}{2}}dx
+\int_{\mathbb{R}^N}|\nabla \varphi|^{\frac{N}{2}}dx+\int_{\mathbb{R}^N}|\varphi|^{\frac{N}{2}}dx,\]
where \(N\geq4\), \(\displaystyle w_{\sigma}(x)\) is given by \eqref{eq:1.2} with \(\sigma\in\left(\frac{N^2-4N+2}{N(N-2)},1\right)\).

By \cite[Lemma 1]{BJ2025} and the arguments of \cite{AOJ}, the embedding \(E\hookrightarrow L^{q}(\mathbb{R}^N)\) is continuous for all \(q \geq\frac{N}{2}\). Moreover, \(E\) is compactly embedded in \(L^{q}(\mathbb{R}^N)\) for all \(q > \frac{N}{2}\) (see \cite[Lemma 3]{BJ2025}).

\begin{lemma}[Radial estimate, \cite{BJ2025}]\label{lem:2.1}
Let \(\varphi\in E\). Then there exists a constant \(C>0\), depending only on \(N\), such that
\[
|\varphi(x)|\leq C\,|x|^{-\frac{N-1}{2}}\|\varphi\|^{\frac12}\qquad\text{for } |x|\ge1.
\]
In particular, for every compact set \(K\subset\mathbb{R}^N\), there exists \(C_K>0\) with \(|\varphi(x)|\le C_K\|\varphi\|^{1/2}\) for all \(x\in K\).
\end{lemma}

\begin{remark}
By applying this lemma and the classical Sobolev embedding theorem, we obtain the continuous embedding:
\[
E\hookrightarrow L^q(\mathbb{R}^N)~~~\mbox{for all}~q\geq\frac{N}{2}.
\]
Moreover, the compactness of the embedding \(E\hookrightarrow\hookrightarrow L^q(\mathbb{R}^N)\) holds for all \(q>\frac{N}{2}\). This compact embedding plays a crucial role in the compactness analysis of Sections 3 and 4.
\end{remark}

\medskip

Consider the hypothesis \((a_1)\), which implies
\[
k_1 t^\frac{N}{2} \leq A(t^\frac{N}{2}) \leq k_2 t^\frac{N}{2}
\]
for \(t > 0\). Consequently, the functional \(\mathcal{J} : E \rightarrow \mathbb{R}\) given by
\[ \mathcal{J}(\varphi) = \frac{2}{N} \int_{\mathbb{R}^N}w_{\sigma}(x) A\left(|\Delta \varphi|^\frac{N}{2}\right) \, dx
+\frac{2}{N}\int_{\mathbb{R}^N}(|\nabla \varphi|^{\frac{N}{2}}+|\varphi|^{\frac{N}{2}})\,dx
- \int_{\mathbb{R}^N} F(\varphi) \, dx \]
is well-defined. Moreover, its derivative is given by
\begin{align*}
\mathcal{J}'(\varphi)u
={}& \int_{\mathbb{R}^N} w_{\sigma}(x)\,a\!\left(|\Delta \varphi|^\frac{N}{2}\right)|\Delta \varphi|^{\frac{N}{2}-2}\Delta \varphi\,\Delta u \, dx \\
&+\int_{\mathbb{R}^N}|\nabla \varphi|^{\frac{N}{2}-2}\nabla \varphi\cdot\nabla u\,dx
+\int_{\mathbb{R}^N}|\varphi|^{\frac{N}{2}-2}\varphi u\,dx
- \int_{\mathbb{R}^N} f(\varphi)u \, dx,
\end{align*}
for all \(u\in E\). This establishes that \(\mathcal{J}\) is a \(C^1\) functional on \(E\), and its critical points correspond to weak solutions of (\ref{eq:1.1}). The Nehari manifold associated with \(\mathcal{J}\) is defined as
\[ \mathcal{N} = \big\{\varphi \in E \setminus \{0\} : \mathcal{J}'(\varphi)\varphi = 0\big\}. \]

\smallskip

Our approach consists in minimizing the energy functional \(\mathcal{J}\) on the Nehari manifold \(\mathcal{N}\), namely, we look for critical points of \(\mathcal{J}\) constrained to \(\mathcal{N}\):
\[
c = \inf_{\varphi \in \mathcal{N}} \mathcal{J}(\varphi).
\]

Note that, from \((f_2)\), for any \(\varepsilon > 0\), there exists \(\delta > 0\) such that
\begin{equation}\label{eq:2.3}
    |f(t)| \leq \varepsilon |t|^{\beta-1}, \quad \forall\,0<|t|\leq \delta,
\end{equation}
and
\begin{equation}\label{eq:2.4}
    |F(t)| \leq \frac{2}{N} \varepsilon |t|^\beta, \quad \forall\,0<|t|\leq \delta.
\end{equation}

Furthermore, from the growth assumption on \(f\) at infinity, for any given \(\alpha > \alpha_0\), there exists \(K_\varepsilon > 0\) such that
\[
 |f(t)| \leq \varepsilon \big(\exp(\alpha |t|^{\gamma})-1\big), \quad \forall\, t \geq K_\varepsilon.
\]
In particular, for \(q>\frac{N}{2}\),
\begin{equation}\label{eq:2.5}
    |f(t)t| \leq \frac{\varepsilon}{K_\varepsilon^{q-1}} |t|^{q} \big(\exp\big(\alpha |t|^{\gamma}\big)-1\big).
\end{equation}
Hence, using \((f_3)\), for any \(\varepsilon > 0\), there exists a positive constant \(\widetilde{K}_\varepsilon\) such that
\begin{equation}\label{eq:2.6}
   |F(t)| \leq \frac{\varepsilon}{\widetilde{K}_\varepsilon^{q-1}}|t|^{q}  \big(\exp\big(\alpha |t|^{\gamma}\big)-1\big), \quad \forall\, t \geq \widetilde{K}_\varepsilon.
\end{equation}

Consequently, for all \(\varepsilon > 0\), all \(\alpha > \alpha_0\) and every \(q > \frac{N}{2}\), there exist \(C_\varepsilon > 0\) and \(\widetilde{C}_\varepsilon>0\) such that
\begin{equation}\label{eq:2.7}
    |f(t)t| \leq \varepsilon  |t|^\beta  + C_\varepsilon  |t|^q \big(\exp\big(\alpha |t|^{\gamma}\big)-1\big)
\end{equation}
and
\begin{equation} \label{eq:2.8}
     |F(t)|  \leq \frac{2\varepsilon}{N} |t|^\beta  + \widetilde{C}_\varepsilon  |t|^q \big(\exp\big(\alpha |t|^{\gamma}\big)-1\big) ,
\end{equation}
for all \(t\in\mathbb R\).

\smallskip

In the next result, we prove that \(\mathcal{N}\) is not empty and that \(\mathcal{J}\) restricted to \(\mathcal{N}\) is bounded from below.

\begin{lemma}\label{lem:2.2}
\begin{itemize}
\item[(i)] For every $\varphi\in E\setminus\{0\}$,
there exists a unique $t_\varphi>0$ such that
$t_\varphi\varphi\in\mathcal N$. In particular, $\mathcal N\neq\emptyset$
and $\mathcal J(\varphi)>0$ for every $\varphi\in\mathcal N$.

\item[(ii)] For every $t\geq0$, $t\neq t_\varphi$, we have
\[
\mathcal J(t\varphi)<\mathcal J(t_\varphi\varphi).
\]
\end{itemize}
\end{lemma}

\begin{proof}
$(i)$ Fix \(\varphi \in E \setminus \{0\}\) and set \(\Psi_\varphi(t) = \mathcal{J}(t\varphi)\), \(t > 0\). Then \(t\varphi \in \mathcal{N}\) iff \(\Psi'_\varphi(t) = 0\). Using \eqref{eq:2.8} with \(\varepsilon\) small, \((a_1)\) and Sobolev embedding, we get \(\Psi_\varphi(t)>0\) for small \(t>0\). From \((a_1)\) and \((f_3)\), \(\Psi_\varphi(t)/|t|^{N/2}\to-\infty\) as \(t\to+\infty\), hence \(\Psi_\varphi\) attains a positive maximum at some \(t_\varphi>0\), which satisfies \(\Psi'_\varphi(t_\varphi)=0\), i.e. \(t_\varphi\varphi\in\mathcal N\).

Moreover,
\[
\frac{\Psi'_\varphi(t)}{t^{\frac{N}{2}-1}} = \int_{\mathbb{R}^N} \Big(w_{\sigma}(x)a(|t\Delta \varphi|^\frac{N}{2})|\Delta \varphi|^{\frac{N}{2}}+|\nabla \varphi|^{\frac{N}{2}}+|\varphi|^{\frac{N}{2}}- \frac{f(t\varphi)}{ |t\varphi|^{\frac{N}{2}-2}t\varphi} |\varphi|^{\frac{N}{2}} \Big)\,dx
\]
is strictly decreasing by \((a_3)\) and \((f_4)\). Hence it vanishes exactly once: \(t_\varphi\) is unique.

$(ii)$ Since \(t_\varphi\) is the unique global maximum point of \(\Psi_\varphi\) and \(\Psi_\varphi(t_\varphi)>0\), we get \(\mathcal J(t\varphi)<\mathcal J(t_\varphi\varphi)\) for \(t\neq t_\varphi\), and \(\mathcal{J}(\varphi)>0\) on \(\mathcal{N}\).
\end{proof}

\begin{lemma}\label{lem2.2}
Assume that \((f_1)-(f_4)\) and \((a_1)-(a_3)\) hold. Then for any \(\varphi \in E\), \(\varphi \neq 0\), such that \(\langle \mathcal{J}'(\varphi),\varphi\rangle\leq0\), the unique maximum point \(s_\varphi\) of \(\Psi_{\varphi}\) on \(\mathbb{R}_+\) satisfies \(0< s_\varphi\leq 1\).
\end{lemma}

\begin{proof}
Write \(\Psi_\varphi'(t)=t^{\frac N2-1}\big(P_\varphi(t)+C_\varphi-Q_\varphi(t)\big)\), where
\[
P_\varphi(t)=\int_{\mathbb{R}^N} w_\sigma(x)a\left(t^{\frac N2}|\Delta \varphi|^{\frac N2}\right)|\Delta \varphi|^{\frac N2}dx,\quad
Q_\varphi(t)=\int_{\mathbb{R}^N}\frac{f(t\varphi)}{|t\varphi|^{\frac N2-2}(t\varphi)}|\varphi|^{\frac N2}dx,
\]
and \(C_\varphi=\int_{\mathbb{R}^N}(|\nabla \varphi|^{\frac N2}+|\varphi|^{\frac N2})dx\). By \((a_3)\), \(P_\varphi\) is decreasing; by \((f_4)\), \(Q_\varphi\) is increasing. Hence \(H_\varphi:=P_\varphi+C_\varphi-Q_\varphi\) is decreasing. Since \(H_\varphi(s_\varphi)=0\) and \(H_\varphi(1)\le0\), if \(s_\varphi>1\) we would get \(0=H_\varphi(s_\varphi)<H_\varphi(1)\le0\), a contradiction. Thus \(0<s_\varphi\le1\).
\end{proof}

\noindent\textbf{Remark.} If \(\varphi \in \mathcal{N}\), then \(s_\varphi = 1\) is the unique maximum point of \(\Psi_\varphi\), since \(\Psi'_\varphi(1) = 0\) and \(t\mapsto\Psi'_\varphi(t)/t^{\frac{N}{2}-1}\) is decreasing.

\begin{lemma}\label{lem:2.3} Assume that \((f_1)-(f_4)\) and \((a_1)-(a_3)\) hold.
\begin{itemize}
\item[(i)] There exists a constant \(C > 0\) such that \(C \leq \|\varphi\|\) for every \(\varphi \in \mathcal{N}\).
\item[(ii)] \(\displaystyle\mathcal{J}(\varphi) \geq \Big(2\frac{\min(k_1,1)}{N}- \frac{k_2}{\theta}\Big)\|\varphi\|^{\frac{N}{2}}\) for every \(\varphi\in\mathcal N\).
\end{itemize}
\end{lemma}

\begin{proof}
$(i)$ Suppose \(\varphi_n\in\mathcal N\) with \(\varphi_n\to0\). Using the Nehari identity and \eqref{eq:2.7}, then Hölder and Theorem \ref{th1.3} with \(\|\varphi_n\|\le(\alpha_\sigma/\alpha s)^{1/\gamma}\) for large \(n\), we get
\[
(\min(k_1,1)-\varepsilon C)\|\varphi_n\|^{\frac{N}{2}} \leq MC_\varepsilon C' \|\varphi_n\|^q,
\]
which is impossible for \(q>\frac N2\) and \(\varepsilon\) small when \(\|\varphi_n\|\to0\). Hence \(\|\varphi_n\|\ge C>0\).

$(ii)$ For \(\varphi\in\mathcal N\), using \((f_3)\), \((a_1)\) and \((a_3)\),
\[
\mathcal{J}(\varphi)=\mathcal{J}(\varphi)-\frac1\theta\langle\mathcal{J}'(\varphi),\varphi\rangle
\geq \Big(2\frac{\min(k_1,1)}{N}- \frac{k_2}{\theta}\Big)\|\varphi\|^{\frac{N}{2}}.
\]
\end{proof}

\begin{lemma}\label{lem:2.4}
If \((\varphi_n) \subset \mathcal{N}\) is a minimizing sequence for \(c\), then \((\varphi_n)\) is bounded.
\end{lemma}

\begin{proof}
From \(\mathcal{J}(\varphi_n)\to c\) and \(\mathcal{J}'(\varphi_n)\varphi_n = 0\), using \((a_1)\), \((a_3)\) and \((f_3)\),
\[
c + o_n(1) = \mathcal{J}(\varphi_n) - \frac{1}{\theta}\mathcal{J}'(\varphi_n)\varphi_n \geq \Big(2\frac{\min(k_1,1)}{N}- \frac{k_2}{\theta}\Big)\|\varphi_n\|^{\frac{N}{2}},
\]
and \(\theta>\frac{Nk_2}{2\min(k_1,1)}\) gives the boundedness.
\end{proof}

\begin{lemma}\label{lem:2.5}
If \(\varphi_0 \in \mathcal{N}\) is such that \(\mathcal{J}(\varphi_0) = c = \min_{\mathcal{N}} \mathcal{J}\), then \(\mathcal{J}'(\varphi_0) = 0\).
\end{lemma}

\begin{proof}
Assume \(\mathcal J'(\varphi_0)\neq0\). Then there exist \(\iota>0\), \(\delta\in(0,\|\varphi_0\|)\) with \(\|\mathcal J'(v)\|\ge\iota\) for \(\|v-\varphi_0\|\le\delta\). Let \(h(\rho)=\rho\varphi_0\), \(\rho\in\overline D=(1-\mu,1+\mu)\) with \(\mu\) small. By Lemma \ref{lem:2.2}, \(\mathcal J(h(\rho))<m:=\mathcal J(\varphi_0)\) for \(\rho\neq1\) and \(\overline m:=\max_{\partial D}\mathcal J(h(\rho))<m\).

Choose \(\epsilon<\min\{(m-\overline m)/2,\iota\delta/32\}\) and apply the quantitative deformation lemma \cite[Lemma 2.3]{Wi} with \(S=B_{\delta/2}(\varphi_0)\), \(\delta'=\delta/4\). We obtain \(\eta\in C([0,1]\times E,E)\) such that \(\eta(1,\mathcal J^{m+\epsilon}\cap S)\subset\mathcal J^{m-\epsilon}\) and \(\|\eta(t,v)-v\|\le\delta/4\). Set \(\overline h(\rho)=\eta(1,h(\rho))\); then \(\mathcal J(\overline h(\rho))\le m-\epsilon\) for all \(\rho\in\overline D\).

Consider \(\Upsilon_1(\rho)=\frac1\rho\langle\mathcal J'(\overline h(\rho)),\overline h(\rho)\rangle\). On \(\partial D\), \(\overline h=h\), so \(\Upsilon_1=\Upsilon_0(\rho)=\frac{d}{d\rho}\mathcal J(\rho\varphi_0)\), and \(\Upsilon_0(1-\mu)>0>\Upsilon_0(1+\mu)\). By continuity there is \(\overline\rho\in D\) with \(\langle\mathcal J'(\overline h(\overline\rho)),\overline h(\overline\rho)\rangle=0\), and \(\overline h(\overline\rho)\neq0\) since \(\|\overline h(\overline\rho)-\varphi_0\|<\delta/2<\|\varphi_0\|\). Hence \(\overline h(\overline\rho)\in\mathcal N\), but \(\mathcal J(\overline h(\overline\rho))\le m-\epsilon<m\), contradicting the definition of \(m\). Thus \(\mathcal J'(\varphi_0)=0\).
\end{proof}

%%%%%%%%%%%%%%%%%%%%%%%%%%%%%%%%%%%%%%%%%%%%%%%%%%%%%%%%%%%%%%%%%%%%%%%%%%%%%%%%%%%%%%%
\section{Subcritical case}

\begin{lemma}\label{lem:3.1}
For a minimizing sequence \((\varphi_n) \subset \mathcal{N}\) with respect to \(c\), there exists \(\varphi \in E\) such that
\[
\int_{\mathbb{R}^N} f(\varphi_n)\varphi_n\,dx \to \int_{\mathbb{R}^N} f(\varphi)\varphi\,dx
\quad\text{and}\quad
\int_{\mathbb{R}^N} F(\varphi_n)\,dx \to \int_{\mathbb{R}^N} F(\varphi)\,dx.
\]
\end{lemma}

\begin{proof}
By Lemma \ref{lem:2.4}, \((\varphi_n)\) is bounded, so up to a subsequence \(\varphi_n\to\varphi\) a.e. and \(f(\varphi_n)\varphi_n\to f(\varphi)\varphi\) a.e. By \eqref{eq:2.7},
\[
|f(\varphi_n)\varphi_n| \leq \varepsilon |\varphi_n|^\beta + C_\varepsilon |\varphi_n|^q \big(e^{\alpha |\varphi_n|^{\gamma}}-1\big).
\]
Since we are in the subcritical case, \(\alpha>0\) can be chosen arbitrarily small. Taking \(s,s'>1\) with \(1/s+1/s'=1\) and \(\alpha s K^\gamma\le\alpha_\sigma\) (where \(K\) bounds \(\|\varphi_n\|\)), Theorem \ref{th1.3} gives
\[
\int_{\mathbb{R}^N} \big(e^{\alpha s |\varphi_n|^{\gamma}}-1\big)\,dx \leq M.
\]
Hence \(e^{\alpha|\varphi_n|^\gamma}-1\) is bounded in \(L^s\) and converges weakly to \(e^{\alpha|\varphi|^\gamma}-1\) in \(L^s\) (Kavian \cite[Lemma 4.8]{Kavian}). Since \(\varphi_n\to\varphi\) in \(L^{qs'}\), we get
\[
\int_{\mathbb{R}^N} |\varphi_n|^q \big(e^{\alpha |\varphi_n|^\gamma}-1\big) dx \longrightarrow \int_{\mathbb{R}^N} |\varphi|^q \big(e^{\alpha |\varphi|^\gamma} -1\big)dx.
\]
The generalized dominated convergence theorem then yields the two limits. The second one follows from \((f_3)\), which gives \(|F(\varphi_n)|\le\frac1\theta|f(\varphi_n)\varphi_n|\).
\end{proof}

\subsection{Proof of Theorem \ref{th:1.1}}

\begin{proof}
By Lemma \ref{lem:2.2}, \(\mathcal{N} \neq \emptyset\), and by Lemma \ref{lem:2.4} any minimizing sequence \((\varphi_n) \subset \mathcal{N}\) for \(c\) is bounded. Up to a subsequence, \(\varphi_n \rightharpoonup \varphi\) in \(E\) and \(\varphi_n \to \varphi\) a.e. By Lemma \ref{lem:3.1}, the nonlinear terms converge. Arguing as in Lemma \ref{lem:3.2} below, \(\varphi \not\equiv 0\) and \(\varphi\) is a minimizer of \(\mathcal{J}\) on \(\mathcal{N}\). By Lemma \ref{lem:2.5}, \(\mathcal{J}'(\varphi)=0\), hence \(\varphi\) is a nontrivial weak solution of \eqref{eq:1.1} with minimal energy.
\end{proof}

%%%%%%%%%%%%%%%%%%%%%%%%%%%%%%%%%%%%%%%%%%%%%%%%%%%%%%%%%%%%%%%%%%%%%%%%%%%%%%%%%%%%%%%%
\section{Critical case}

\subsection{An auxiliary problem}

We investigate the auxiliary problem
$$
(P)~~~~\left\{
  \begin{array}{rrccll}
    \Delta \Big(w_{\sigma}(x)a(|\Delta \varphi|^\frac{N}{2})|\Delta \varphi|^{\frac{N}{2}-2}\Delta \varphi\Big)
    -\operatorname{div}(|\nabla \varphi|^{\frac{N}{2}-2}\nabla \varphi)+|\varphi|^{\frac{N}{2}-2}\varphi &=& |\varphi|^{r-2}\varphi &\text{ in }& \mathbb{R}^N, \\[1mm]
    \varphi \in E,
  \end{array}
\right.
$$
where \(r\) is the constant from \((f_5)\). The associated functional and Nehari manifold are
\[
\mathcal{J}_r(\varphi) =  \frac{2}{N} \int_{\mathbb{R}^N}w_{\sigma}(x) A\left(|\Delta \varphi|^\frac{N}{2}\right) \, dx
+\frac{2}{N}\int_{\mathbb{R}^N}(|\nabla \varphi|^{\frac{N}{2}}+|\varphi|^{\frac{N}{2}})\,dx
- \frac{1}{r} \int_{\mathbb{R}^N} |\varphi|^r \,dx,
\]
\[
\mathcal{N}_r = \big\{\varphi \in E \mid \varphi \neq 0, \mathcal{J}'_r(\varphi)\varphi = 0\big\}.
\]

\begin{lemma}\label{ljp1}
For every \(\varphi\in E \setminus\{0\}\), there exists a unique \(t_\varphi>0\) such that \(t_\varphi \varphi\in\mathcal N_r\). Moreover,
\begin{equation}\label{JP1}
\mathcal{J}_r(t_\varphi \varphi)=\max_{t\geq0}\mathcal{J}_r(t\varphi)
~~\mbox{and}~~
\mathcal{J}_r(\varphi) \geq \left(\frac{2\min(k_1,1)}{N}
-\frac{\max(k_2,1)}{r}\right)\|\varphi\|^{\frac{N}{2}}.
\end{equation}
\end{lemma}

\begin{proof}
Set \(\gamma_\varphi(t)=\mathcal{J}_r(t\varphi)\). Since \(A(t)\le k_2 t\) and \(r>\frac N2\), \(\gamma_\varphi(t)\to-\infty\) as \(t\to+\infty\); since \(A(t)\ge k_1 t\), \(\gamma_\varphi(t)>0\) for small \(t>0\). Hence \(\gamma_\varphi\) has a positive global maximum at some \(t_\varphi>0\), and \(\gamma_\varphi'(t_\varphi)=0\), i.e. \(t_\varphi\varphi\in\mathcal N_r\).

For uniqueness, note that the sign of \(\gamma_\varphi'(t)/t^{\frac N2-1}\) is that of
\[
\Psi_\varphi(t)=\int_{\mathbb{R}^N}\big( w_\sigma(x) a\left(t^{\frac{N}{2}}|\Delta \varphi|^{\frac{N}{2}}\right)  |\Delta \varphi|^{\frac{N}{2}}+|\nabla \varphi|^{\frac{N}{2}}+|\varphi|^{\frac{N}{2}}\big) dx
- t^{r-\frac{N}{2}} \int_{\mathbb{R}^N} |\varphi|^r \, dx,
\]
which is strictly decreasing on \((0,+\infty)\) by \((a_3)\) (first term decreasing) and \(r>\frac N2\) (second term decreasing). Since \(\Psi_\varphi(t)\to\min(k_1,1)\|\varphi\|^{N/2}>0\) as \(t\to0^+\) and \(\Psi_\varphi(t)\to-\infty\) as \(t\to+\infty\), there is a unique zero \(t_\varphi\), the unique global maximum of \(\gamma_\varphi\).

Finally, for \(\varphi\in\mathcal N_r\), using the Nehari identity and \(a\le k_2\),
\[
\mathcal{J}_r(\varphi) \geq \left(\frac{2\min(k_1,1)}{N}-\frac{\max(k_2,1)}{r}\right)\|\varphi\|^{\frac N2}>0
\]
since \(r>\frac{N\max(k_2,1)}{2\min(k_1,1)}\).
\end{proof}

\begin{lemma}\label{ljp2}
There exists a constant \(\kappa_0>0\) such that, for every \(\varphi\in\mathcal N_r\),
\[
\|\varphi\|\geq\kappa_0
\quad\text{and}\quad
\mathcal{J}_r(\varphi) \geq \left(\frac{2\min(k_1,1)}{N}-\frac{\max(k_2,1)}{r}\right)\|\varphi\|^{\frac{N}{2}}.
\]
In particular, \(c_r>0\).
\end{lemma}

\begin{proof}
The lower bound \(\|\varphi\|\ge\kappa_0\) follows as in Lemma \ref{lem:2.3}, using the compact embedding \(E\hookrightarrow L^r(\mathbb R^N)\) and \(r>\frac N2\). The second estimate is the last inequality of Lemma \ref{ljp1}.
\end{proof}

\begin{lemma}\label{ljp3}
There exists \(v_r\in\mathcal N_r\) such that
\[
\mathcal J_r(v_r)=c_r
=\inf_{\mathcal N_r}\mathcal J_r.
\]
Moreover,
\begin{equation}\label{cr}
c_r\geq
\big(\frac{2r-N}{Nr}\big)
\int_{\mathbb{R}^N}|v_r|^r\,dx.
\end{equation}
\end{lemma}

\begin{proof}
Let \((w_n)\subset\mathcal N_r\) be a minimizing sequence. Since \(A(t)\ge ta(t)\) by \((a_3)\) and \(B(w_n)=D_r(w_n)\) (Nehari identity), where \(B\) is the principal part and \(D_r(\varphi)=\int|\varphi|^r\),
\[
\mathcal J_r(w_n)=\frac2N I(w_n)-\frac1rD_r(w_n)\ge\left(\frac2N-\frac1r\right)D_r(w_n).
\]
Since \(r>\frac N2\), \((D_r(w_n))\) is bounded; using \(a\ge k_1\), \((w_n)\) is bounded in \(E\). Up to a subsequence, \(w_n\rightharpoonup v\) in \(E\) and \(w_n\to v\) in \(L^r\). If \(v=0\), then \(D_r(w_n)\to0\), hence \(B(w_n)\to0\), so \(\|w_n\|\to0\), contradicting Lemma \ref{ljp2}. Thus \(v\neq0\).

By Lemma \ref{ljp1}, there is a unique \(s_v>0\) with \(s_vv\in\mathcal N_r\). By \((a_2)\), \(\xi\mapsto A(|\xi|^{N/2})\) is convex and continuous, so the principal part of \(\mathcal J_r\) is weakly lower semicontinuous. Hence
\[
\mathcal J_r(s_vv)\le\liminf_{n}\mathcal J_r(s_vw_n)\le\lim_n\mathcal J_r(w_n)=c_r,
\]
where the second inequality uses that \(t=1\) is the maximum of \(t\mapsto\mathcal J_r(tw_n)\). Since \(s_vv\in\mathcal N_r\), \(c_r\le\mathcal J_r(s_vv)\), so equality holds and \(v_r=s_vv\) is a minimizer. The estimate \eqref{cr} follows from \(A(t)\ge ta(t)\) and the Nehari identity.
\end{proof}

\begin{lemma}\label{lem:4.1}
The value \(c = \inf_\mathcal{N} \mathcal{J}\) satisfies
\[
c\leq
c_r\left(\frac{\max(k_2,1)}{\min(k_1,1)}\right)^{\frac{2r}{2r-N}}
\frac{1}{\tau^{\frac{N}{2r-N}}}.
\]
\end{lemma}

\begin{proof}
Let \(v_r\in\mathcal N_r\) with \(\mathcal J_r(v_r)=c_r\) and \(\mathcal J_r'(v_r)=0\). By \((f_5)\) and \(\tau>1\),
\[
\langle\mathcal J'(v_r),v_r\rangle\le(1-\tau)\int|v_r|^r<0.
\]
By Lemma \ref{lem2.2}, there is \(\xi\in(0,1)\) with \(\xi v_r\in\mathcal N\), so \(c\le\mathcal J(\xi v_r)\). Using \((a_1)\), \((f_5)\) and \(\min(k_1,1)\|v_r\|^{N/2}\le\int|v_r|^r\),
\[
c\leq\left[\frac{2\max(k_2,1)}{N\min(k_1,1)}\xi^{\frac N2}-\frac{\tau}{r}\xi^r\right]\int|v_r|^r.
\]
By \eqref{cr}, \(\int|v_r|^r\le\frac{Nr}{2r-N}c_r\), hence
\[
c\leq\frac{Nr}{2r-N}c_r\max_{\xi\ge0}\left[\frac{2\max(k_2,1)}{N\min(k_1,1)}\xi^{\frac N2}-\frac{\tau}{r}\xi^r\right].
\]
The maximum is computed explicitly:
\[
\max_{\xi\ge0}\left[\frac{2\max(k_2,1)}{N\min(k_1,1)}\xi^{\frac N2}-\frac{\tau}{r}\xi^r\right]
=\frac{2r-N}{Nr}\left(\frac{\max(k_2,1)}{\min(k_1,1)}\right)^{\frac{2r}{2r-N}}\frac{1}{\tau^{\frac N{2r-N}}},
\]
which gives the claim.
\end{proof}

\begin{lemma}\label{lem:4.2}
If $(\varphi_n) \subset \mathcal{N}$ is a minimizing sequence for $c$, then
\[
\limsup_{n \to \infty} \|\varphi_n\|^{\gamma} \leq \frac{\alpha_\sigma}{2(\alpha_0 + \delta)}.
\]
\end{lemma}

\begin{proof}
From Lemma \ref{lem:2.4},
\[
\|\varphi_n\|^{N/2} \leq \frac{c N \theta}{(2\min (k_1,1)\theta - Nk_2)} + o_n(1).
\]
Inserting the estimate on \(c\) from Lemma \ref{lem:4.1} and using \(\tau>\tau^*\) from \((f_5)\), we obtain
\[
\|\varphi_n\|^{N/2} \leq  \Big(\frac{\alpha_\sigma}{2(\alpha_0 + \delta)}\Big)^{\frac{N}{2\gamma}} + o_n(1),
\]
which is the claim.
\end{proof}

\begin{lemma}\label{lem:4.3}
If $(\varphi_n)\subset\mathcal N$ is a minimizing sequence for $c$, then, up to a subsequence, there exists $\varphi\in E$ such that $\varphi_n\rightharpoonup \varphi$ in $E$, $\varphi_n\to \varphi$ a.e.\ in $\mathbb R^N$, and
\[
\int_{\mathbb R^N}f(\varphi_n)\varphi_n\,dx\to\int_{\mathbb R^N}f(\varphi)\varphi\,dx,
\qquad
\int_{\mathbb R^N}F(\varphi_n)\,dx\to\int_{\mathbb R^N}F(\varphi)\,dx .
\]
\end{lemma}

\begin{proof}
By Lemma \ref{lem:4.2}, \((\varphi_n)\) is bounded. Up to a subsequence, \(\varphi_n\rightharpoonup\varphi\) in \(E\) and \(\varphi_n\to\varphi\) in \(L^t\) for all \(t>\frac N2\). Set \(\alpha=\alpha_0+\delta\) and fix \(s\in(1,2)\), \(q>\beta\). By Lemma \ref{lem:4.2}, \(s\alpha\|\varphi_n\|^\gamma\le\alpha_\sigma\) for large \(n\), so Theorem \ref{th1.3} gives
\[
\int_{\mathbb R^N}\big(e^{s\alpha|\varphi_n|^\gamma}-1\big)dx\le K.
\]
Hence \(G_n:=e^{\alpha|\varphi_n|^\gamma}-1\) is bounded in \(L^s\) and converges weakly to \(G=e^{\alpha|\varphi|^\gamma}-1\) in \(L^s\). Since \(|\varphi_n|^q\to|\varphi|^q\) in \(L^{s'}\), we get
\[
\int_{\mathbb R^N}|\varphi_n|^q\big(e^{\alpha|\varphi_n|^\gamma}-1\big)dx\longrightarrow\int_{\mathbb R^N}|\varphi|^q\big(e^{\alpha|\varphi|^\gamma}-1\big)dx.
\]
The generalized dominated convergence theorem applied to \eqref{eq:2.7} then yields the two limits, using \((f_3)\) for \(F\).
\end{proof}

\begin{lemma}\label{lem:3.2}
There exists \(v_0 \in E\) such that \(\mathcal{J}(v_0) = c\).
\end{lemma}

\begin{proof}
Let \((\varphi_n) \subset \mathcal{N}\) be a minimizing sequence for \(c\). By Lemma \ref{lem:2.4} it is bounded, so \(\varphi_n\rightharpoonup \varphi_0\) in \(E\). If \(\varphi_0\equiv0\), then by \((a_1)\) and Lemma \ref{lem:4.3},
\[
\min(k_1,1)\|\varphi_n\|^{\frac{N}{2}} \leq \int_{\mathbb R^N} f(\varphi_n)\varphi_n\,dx \to 0,
\]
contradicting Lemma \ref{lem:2.3}. Hence \(\varphi_0\not\equiv0\). Let \(t_0=t_{\varphi_0}>0\) be given by Lemma \ref{lem:2.2}, so that \(v_0:=t_0\varphi_0\in\mathcal N\). By weak lower semicontinuity of the principal part,
\[
\langle\mathcal J'(v_0),v_0\rangle\le\liminf_{n}\langle\mathcal J'(\varphi_n),\varphi_n\rangle=0,
\]
and since \(\Psi_{\varphi_0}'>0\) on \((0,t_0)\), we get \(t_0\le1\). By Lemma \ref{lem:4.3} and the generalized dominated convergence theorem (using \(0\le F(t_0\varphi_n)\le F(\varphi_n)\)),
\[
\int_{\mathbb R^N}F(t_0\varphi_n)\,dx\to\int_{\mathbb R^N}F(t_0\varphi_0)\,dx.
\]
Therefore, using Lemma \ref{lem:2.2},
\[
c \leq \mathcal{J}(v_0) \leq \liminf_{n} \mathcal{J}(t_0\varphi_n)\le\liminf_{n}\max_{t\ge0}\mathcal{J}(t\varphi_n)=\lim_n\mathcal{J}(\varphi_n)=c.
\]
Hence \(\mathcal{J}(v_0)=c\), and \(\mathcal{J}'(v_0)=0\) by Lemma \ref{lem:2.5}.
\end{proof}

\subsection{Proof of Theorem \ref{th:1.2}}

\begin{proof}
By Lemma \ref{lem:3.2}, there exists \(v_0 \in \mathcal{N}\) such that \(\mathcal{J}(v_0) = c\). By Lemma \ref{lem:2.5}, \(\mathcal{J}'(v_0) = 0\), hence \(v_0\) is a nontrivial weak solution of \eqref{eq:1.1} with minimal energy.
\end{proof}

\medskip

\noindent{\bf Funding information:} The author states no funding involved.

\medskip

\noindent{\bf Conflict of interest:} The author states no conflict of interest.

%%%%%%%%%%%%%%%%%%%%%%%%%%%%%%%%%%%%%%%%%%%%%%%%%%%%%%%%%%%%%%%%%%%%%%%%%%%%%%%%%%%%%%%%%%%%

\end{document}